\documentclass[11pt,a4paper]{article}

\usepackage{amsmath,amssymb,amsthm}
\usepackage{booktabs}
\usepackage[margin=2.5cm]{geometry}
\usepackage{hyperref}
\usepackage{enumitem}
\usepackage{tikz}
\usepackage{url}

\hypersetup{
  colorlinks=true,
  linkcolor=blue,
  citecolor=blue,
  urlcolor=blue
}

\newcommand{\MaxLA}{\operatorname{MaxLA}}

\newcommand{\ind}{\mathbf{1}}
\newcommand{\E}{\mathbb{E}}
\newcommand{\ThetaGraph}{\Theta}

\newtheorem{theorem}{Theorem}[section]
\newtheorem{lemma}[theorem]{Lemma}
\newtheorem{corollary}[theorem]{Corollary}
\newtheorem{proposition}[theorem]{Proposition}
\newtheorem{definition}[theorem]{Definition}
\newtheorem{remark}[theorem]{Remark}
\newtheorem{openproblem}{Open Problem}[section]

\begin{document}

\title{Tight Bounds and Extremal Structures for the Maximum Linear Arrangement of Bicyclic Graphs}

\author{Meiping Xu\\
School of Mathematics and Statistics,\\
Beijing Technology and Business University, Beijing 102488, China\\
\texttt{xmping@th.btbu.edu.cn}}

\date{}

\maketitle

\begin{abstract}
We study the Maximum Linear Arrangement problem (MaxLA) for connected simple graphs. Our main result is a tight upper bound for connected bicyclic graphs: for every connected bicyclic graph \(G\) on \(n\ge9\) vertices,
\[
S(G)\le M_n+2n-7,
\qquad
M_n=\binom n2+\left\lfloor\frac{(n-2)^2}{4}\right\rfloor ,
\]
and the bound is sharp. Within the range \(n\ge9\), for even \(n\) the extremal graph is unique up to isomorphism (the two choices \(p\) and \(q\) coincide), while for odd \(n\) there are exactly two nonisomorphic extremal graphs, obtained from a balanced bistar by choosing whether the low-end block contains \(p\) or \(q\) leaves and adding two edges from the low-end leaf labeled \(2\) to the high-end leaves labeled \(n-2\) and \(n-1\). The proof combines a two-avoiding-edge lemma with the Compression--Remounting Lemma for trees. This improves the previous weak bicyclic upper bound \(M_n+2n-4\) by \(3\).

We also prove two general lower bounds. First, if \(G\) is a connected bipartite graph with \(n\) vertices and \(m\) edges, then \(S(G)\ge\lceil mn/2\rceil\). Second, if \(G\) has exactly one odd cycle, then
\[
S(G)\ge
\left\lceil
\frac{(m-1)(n-1)}2+n-1
\right\rceil .
\]
As corollaries, bipartite bicyclic graphs satisfy \(S(G)\ge n(n+1)/2\), and bicyclic graphs with exactly one odd cycle satisfy \(S(G)\ge n(n+1)/2-1\). We further give exact MaxLA formulas for complete bipartite and complete multipartite graphs, prove that every bipartite block arrangement of a biregular bipartite graph attains the bipartite lower bound, and give exact values for figure-eight bicyclic graphs, the dumbbell examples \(D(3,3,1)\) and \(D(3,4,1)\), and the bicyclic graph \(H_n=\ThetaGraph(1,2,n-2)\). These results extend the averaging method for odd cycles in unicyclic graphs and the Compression--Remounting Lemma for trees.
\end{abstract}




\section{Introduction}

Let \(G=(V,E)\) be a connected simple graph with \(|V|=n\). For a bijection \(\sigma:V\to\{1,\dots,n\}\), define the linear arrangement value
\[
S(G,\sigma)=\sum_{uv\in E(G)}|\sigma(u)-\sigma(v)|,
\]
and the Maximum Linear Arrangement value
\[
S(G)=\MaxLA(G)=\max_{\sigma:V\to\{1,\dots,n\}} S(G,\sigma).
\]

MaxLA has been extensively studied for trees, cycles and unicyclic graphs. For trees, the tight lower and upper bounds were first established in \cite{FerGomEst2021}. In particular, \cite{FerGomEst2021} proved the tight upper bound
\[
S(T)\le M_n=\binom n2+\left\lfloor\frac{(n-2)^2}{4}\right\rfloor .
\]
Subsequently, \cite{XuTree2026} gave an alternative proof of this upper bound and proved that the lower bound is attained uniquely, up to isomorphism, by the star \(K_{1,n-1}\). Moreover, the proof of the upper bound yields that its equality case is uniquely, up to isomorphism, the balanced bistar.

This paper has two main themes. First, we establish a tight upper bound for general bicyclic graphs, improving the previous weak bound \(M_n+2n-4\) by \(3\) and characterizing the extremal graphs. Second, as a follow-up to \cite{Xu2026}, we extend the bipartite block averaging method to bipartite graphs and to graphs with exactly one odd cycle, and we give exact MaxLA values for several bicyclic families. Related approximation and exact algorithms for MaxLA on bipartite graphs can be found in \cite{Alemany,Hassin2001}.

Our main results are as follows.

\begin{theorem}[Tight upper bound for bicyclic graphs]\label{thm:bicyclic-upper}
Let \(G\) be a connected bicyclic graph on \(n\ge9\) vertices. Then
\[
\boxed{
S(G)\le M_n+2n-7,
\qquad
M_n=\binom n2+\left\lfloor\frac{(n-2)^2}{4}\right\rfloor .
}
\]
The bound is sharp. More precisely, set
\[
p=\left\lceil\frac{n-2}{2}\right\rceil,\qquad
q=\left\lfloor\frac{n-2}{2}\right\rfloor .
\]
Thus \(p=q\) when \(n\) is even, and \(p=q+1\) when \(n\) is odd.

Take a balanced bistar \(B_{p,q}\). In a maximum labeling, one center receives label \(1\) and the other receives label \(n\). If the low-end block contains \(r\) leaves, these are the \(r\) leaves attached to the center labeled \(n\), and they occupy labels \(2,\dots,r+1\); the remaining leaves are attached to the center labeled \(1\) and occupy labels \(r+2,\dots,n-1\). For \(r\in\{p,q\}\), let \(G_n^{(r)}\) denote the graph obtained by adding two edges from the low-end leaf labeled \(2\) to the high-end leaves labeled \(n-2\) and \(n-1\).

Then:
\begin{enumerate}[leftmargin=2em]
\item if \(n\) is even, \(G_n^{(p)}\) is, up to isomorphism, the unique extremal graph;
\item if \(n\) is odd, \(G_n^{(p)}\) and \(G_n^{(q)}\) are nonisomorphic, and they are exactly the two extremal graphs up to isomorphism.
\end{enumerate}
\end{theorem}

Since \(n\ge9\), we have \(p\ge4\) and \(q\ge3\); in particular, both ends contain at least three leaves, so the labels \(2,n-2,n-1\) appearing in the construction are indeed leaves.

\begin{theorem}[Bipartite lower bound]\label{thm:bipartite}
Let \(G\) be a connected bipartite graph with \(n\) vertices and \(m\) edges. Then
\[
\boxed{
S(G)\ge \left\lceil \frac{mn}{2}\right\rceil .
}
\]
\end{theorem}

\begin{theorem}[Lower bound for graphs with exactly one odd cycle]\label{thm:one-odd}
Let \(G\) be a connected simple graph with \(n\) vertices and \(m\) edges, having exactly one odd cycle. Then
\[
\boxed{
S(G)\ge
\left\lceil
\frac{(m-1)(n-1)}2+n-1
\right\rceil .
}
\]
\end{theorem}

For bicyclic graphs with \(m=n+1\), Theorems \ref{thm:bipartite} and \ref{thm:one-odd} give, respectively,
\[
\begin{aligned}
&\text{bipartite bicyclic:} &&S(G)\ge \frac{n(n+1)}2;\\
&\text{exactly one odd cycle:} &&S(G)\ge \frac{n(n+1)}2-1.
\end{aligned}
\]
Both improve the general \(\lfloor n^2/2\rfloor\) lower bound by about \(n/2\).

We also give exact values for complete bipartite and complete multipartite graphs (Theorems \ref{thm:KAB} and \ref{thm:Kmultipartite}), prove the biregular equality family (Proposition \ref{prop:biregular}), give examples with exactly one odd cycle for \(n=6,7\) (Propositions \ref{prop:n6} and \ref{prop:n7}), give exact values for figure-eight bicyclic graphs (Proposition \ref{prop:fig8}), the dumbbell example \(D(3,3,1)\) and the bridged example \(D(3,4,1)\) (Propositions \ref{prop:d331} and \ref{prop:n7}), and compute the exact MaxLA of \(H_n=\ThetaGraph(1,2,n-2)\) (Theorem \ref{thm:Hn}).

\section{Preliminaries}

\subsection{Averaging principle}

If \(\sigma\) is a random permutation, then there is a permutation \(\sigma_0\) with
\[
S(G,\sigma_0)\ge \E_\sigma[S(G,\sigma)].
\]
Since \(S(G,\sigma_0)\) is an integer, if the right-hand side is not an integer then
\[
S(G)\ge \left\lceil \E_\sigma[S(G,\sigma)]\right\rceil .
\]

\subsection{Prefix cuts and cut decomposition}

For a graph \(G\) on \(n\) vertices and a labeling \(\sigma:V(G)\to\{1,\dots,n\}\), define the prefix sets
\[
S_t=\{v\in V(G):\sigma(v)\le t\},\qquad 1\le t\le n-1,
\]
and the prefix cut
\[
\delta(S_t)=\{uv\in E(G):u\in S_t,\ v\notin S_t\}.
\]
Write
\[
c_t(\sigma)=|\delta(S_t)|
\]
for the number of edges crossing the \(t\)-th prefix cut. Each edge \(uv\) with \(|\sigma(u)-\sigma(v)|=d\) crosses exactly \(d\) prefix cuts, so
\[
|\sigma(u)-\sigma(v)|=\sum_{t=1}^{n-1}\ind_{\{uv\in\delta(S_t)\}}.
\]
Summing over all edges gives the cut decomposition
\[
\boxed{
S(G,\sigma)=\sum_{t=1}^{n-1}c_t(\sigma).
}
\tag{C}
\]

\subsection{Bistars and balanced bistars}

\begin{definition}[Bistar and balanced bistar]\label{def:balanced-bistar}
For integers \(p,q\ge 0\), let \(B_{p,q}\) be the tree obtained from two centers \(u,v\) joined by an edge \(uv\), with \(p\) leaves attached to \(u\) and \(q\) leaves attached to \(v\); when \(p=0\) or \(q=0\), this is a star. We call \(B_{p,q}\) balanced if \(|p-q|\le 1\). For \(n\) vertices, \(p+q=n-2\).
\end{definition}

\subsection{Known bounds for trees and unicyclic graphs}

For trees, the tight lower and upper bounds were first established in \cite{FerGomEst2021}. In particular, \cite{FerGomEst2021} proved
\[
S(T)\le M_n=\binom n2+\left\lfloor\frac{(n-2)^2}{4}\right\rfloor
\]
for every tree \(T\) on \(n\) vertices. Later, \cite{XuTree2026} gave an alternative proof of this upper bound and proved that the lower bound
\[
S(T)\ge \binom n2
\]
is attained uniquely, up to isomorphism, by the star \(K_{1,n-1}\). Moreover, the proof of the upper bound yields that its equality case is uniquely, up to isomorphism, the balanced bistar.

\begin{lemma}[Compression--Remounting Lemma \cite{XuTree2026}]\label{lem:compression}
Let \(T\) be a tree on \(n\) vertices and let \(\sigma\) be any fixed labeling. Then there exists a bistar \(B\) on the same vertex set such that, under the inherited labeling \(\sigma|_{V(B)}\),
\[
S(B,\sigma|_{V(B)})\ge S(T,\sigma).
\]
Moreover, the inequality is strict unless \(T\) is a balanced bistar.
\end{lemma}

Consequently, for every tree \(T\) on \(n\) vertices,
\[
S(T)\le M_n=\binom n2+\left\lfloor\frac{(n-2)^2}{4}\right\rfloor ,
\]
with equality iff \(T\) is a balanced bistar.

For unicyclic graphs, \cite{Xu2026} proved the tight bounds
\[
\left\lfloor \frac{n^2}{2}\right\rfloor
\le S(U)\le M_n+n-3,
\tag{1}
\]
and characterized the extremal graphs.

\subsection{The previous weak bound for bicyclic graphs}

Let \(G\) be a connected bicyclic graph on \(n\) vertices, i.e. \(|E(G)|=n+1\). Deleting a non-bridge edge gives a connected unicyclic graph \(U\). By (1),
\[
S(G)\le S(U)+(n-1)\le M_n+2n-4.
\tag{2}
\]
This weak bound is improved by \(3\) in Theorem \ref{thm:bicyclic-upper}. Also, from the unicyclic lower bound and monotonicity under subgraphs,
\[
S(G)\ge \left\lfloor \frac{n^2}{2}\right\rfloor .
\tag{3}
\]
The stronger lower bounds below improve (3).

\section{The tight upper bound for bicyclic graphs}

\subsection{The two-avoiding-edge lemma}

\begin{lemma}[Two-avoiding-edge lemma]\label{lem:two-avoiding}
Let \(G\) be a connected bicyclic graph on \(n\ge9\) vertices and let \(\sigma\) be any labeling. Then there exist two cycle edges \(e_1,e_2\) such that
\[
T=G-\{e_1,e_2\}
\]
is a tree and
\[
|\sigma(e_1)|+|\sigma(e_2)|\le 2n-7.
\tag{4}
\]
\end{lemma}

\begin{proof}
Call a cycle edge \emph{avoiding} if it is incident with neither label \(1\) nor label \(n\). We first record two elementary facts.

\smallskip
\noindent\textbf{Fact A.} If \(e_1,e_2\) are both avoiding, then
\[
|\sigma(e_1)|+|\sigma(e_2)|\le 2n-7.
\]
Indeed, both endpoints lie in \(\{2,\dots,n-1\}\). If the two edges share no endpoint, the four distinct labels give span sum at most
\[
(n-3)+(n-5)=2n-8;
\]
if they share one endpoint, the three distinct labels give span sum at most
\[
(n-3)+(n-4)=2n-7.
\]

\noindent\textbf{Fact B.} If a cycle has no avoiding edge, then its length is at most \(4\), and its minimum edge span is at most \((n-1)/2\).  
Indeed, a cycle of length at least \(5\) must contain an edge whose two endpoints avoid \(\{1,n\}\). If the cycle has length \(3\) or \(4\) and no avoiding edge, then \(1\) and \(n\) lie on the cycle. For a triangle, the two edges other than \(1n\) are incident with \(1\) and \(n\) and have span sum \(n-1\), so one of them has span at most \((n-1)/2\). For a \(4\)-cycle, \(1\) and \(n\) cannot be adjacent, since otherwise the edge between the two remaining vertices would be avoiding. Thus the cycle has the form
\[
1-x-n-y-1,
\]
where \(x,y\in\{2,\dots,n-1\}\). The two arcs from \(1\) to \(n\) are \(1-x-n\) and \(1-y-n\); each has edge-span sum \(n-1\). Hence each arc contains an edge of span at most \((n-1)/2\), and therefore the minimum edge span of the cycle is at most \((n-1)/2\).

We now classify by the core type of \(G\). Hanging trees do not affect whether deleting two cycle edges leaves a tree. They may, however, contain the labels \(1\) or \(n\). If \(1\) or \(n\) lies on a hanging tree, then fewer core edges are incident with \(1\) or \(n\), so the avoiding-edge estimates below only become easier; the same case analysis applies verbatim. Thus we only discuss the core.

\medskip
\noindent\textbf{Case 1: figure-eight or dumbbell core.}  
The core consists of two cycles. Deleting one edge from each cycle leaves a tree.

If both cycles have avoiding edges, take two avoiding edges and apply Fact A. If one cycle has no avoiding edge and the other has an avoiding edge, take a minimum edge from the first cycle (span at most \((n-1)/2\)) and an avoiding edge from the second (span at most \(n-3\)); then
\[
\frac{n-1}{2}+n-3
=\frac{3n-7}{2}
\le 2n-7
\qquad(n\ge7).
\]
If neither cycle has an avoiding edge, take a minimum edge from each; the sum is at most
\[
\frac{n-1}{2}+\frac{n-1}{2}=n-1\le 2n-7.
\]
In all subcases, deleting the two edges destroys both cycles and leaves a tree.

\medskip
\noindent\textbf{Case 2: \(\Theta\)-core.}  
Let the three internally disjoint \(u\)-\(v\) paths be \(P_1,P_2,P_3\). A legal pair must take one edge from each of two different paths; then deleting them leaves a tree.

We use the following observation.

\begin{quote}
\textbf{Observation.} Let \(P\) be a \(u\)-\(v\) path with no avoiding edge. Then every edge of \(P\) is incident with \(1\) or \(n\), so \(P\) has at most \(4\) edges. If \(P\) contains both \(1\) and \(n\), then either it is the single edge \(1n\), or it contains a \(1\)-\(n\) subpath of length at most \(2\); in the latter case one of the two edges of that subpath has span at most \((n-1)/2\). If \(P\) contains only one of \(1,n\), then that vertex is either an internal vertex of \(P\), in which case \(P\) has length at most \(2\), or an endpoint of \(P\), in which case \(P\) has length at most \(1\).
\end{quote}

We now distinguish two subcases.

If at least two of \(P_1,P_2,P_3\) contain an avoiding edge, choose one avoiding edge from each of two such paths and apply Fact A.

Otherwise at most one path contains an avoiding edge, so at least two paths contain no avoiding edge. We claim that from two such paths one can choose one edge from each with total span at most \(2n-7\). Let \(P,Q\) be two internally disjoint \(u\)-\(v\) paths with no avoiding edge.

\begin{itemize}[leftmargin=2em]
\item If \(P\) and \(Q\) each contain exactly one of \(1,n\) as an internal vertex, then the two special vertices are different, and, up to exchanging \(1\) and \(n\), the paths have the forms
\[
u-1-v,\qquad u-n-v.
\]
Writing the labels of \(u,v\) as \(x<y\), the shorter edge of the first path and the shorter edge of the second path have total span
\[
(x-1)+(n-y)=n-1-(y-x)\le n-2\le 2n-7.
\]

\item If one of \(P,Q\) contains both \(1\) and \(n\), call it \(P\). If \(P\) is not the single edge \(1n\), then \(P\) contains a \(1\)-\(n\) subpath of length \(2\), hence an edge \(e_P\) with span at most \((n-1)/2\). For \(Q\), if \(Q\) is not the single edge \(1n\), the observation supplies an edge \(e_Q\) with span at most \(n-2\) (or at most \((n-1)/2\) if \(Q\) contains the other special vertex internally); choosing \(e_P,e_Q\) gives total at most
\[
\frac{n-1}{2}+(n-2)
=\frac{3n-5}{2}
\le 2n-7
\qquad(n\ge9).
\]
If \(Q\) is the single edge \(1n\), do not choose it; use the third path \(R\) instead. If \(R\) contains an avoiding edge, take that avoiding edge together with \(e_P\), giving at most
\[
(n-3)+\frac{n-1}{2}
=\frac{3n-7}{2}
\le 2n-7.
\]
If \(R\) also has no avoiding edge, the observation gives an edge \(e_R\) of span at most \((n-1)/2\); then \(e_P,e_R\) have total span at most
\[
\frac{n-1}{2}+\frac{n-1}{2}=n-1\le 2n-7.
\]
If \(P\) itself is the single edge \(1n\), ignore \(P\) and apply the same argument to the other two paths.

\item If one of \(P,Q\) contains only one special vertex and that vertex is a shared endpoint, call it \(P\). By the observation \(P\) has length at most \(1\). If \(P\) is not the single edge \(1n\), then the edge of \(P\) has span at most \(n-2\). The other path \(Q\) contains both the shared endpoint and the other special vertex; by the observation \(Q\) has an edge of span at most \((n-1)/2\), unless \(Q\) is the single edge \(1n\). If \(Q\) is not the single edge \(1n\), choosing the edge of \(P\) and the short edge of \(Q\) gives total at most
\[
(n-2)+\frac{n-1}{2}
=\frac{3n-5}{2}
\le 2n-7
\qquad(n\ge9).
\]
If \(P\) or \(Q\) is the single edge \(1n\), do not choose it; apply the preceding item to the remaining two paths.

\item The remaining possibility, where both paths use the same special vertex as a shared endpoint, would force two distinct length-\(1\) \(u\)-\(v\) paths, impossible in a simple graph. If the same special vertex were internal to both, the paths would not be internally disjoint.
\end{itemize}

Thus in all subcases we can choose two edges on two different \(u\)-\(v\) paths whose span sum is at most \(2n-7\). Deleting them destroys both cycles and leaves a tree. This proves Case 2.
\end{proof}

\subsection{Proof of the tight upper bound}

\begin{proof}[Proof of Theorem \ref{thm:bicyclic-upper}]
Let \(\sigma\) be any labeling of \(G\). By Lemma \ref{lem:two-avoiding}, choose cycle edges \(e_1,e_2\) such that
\[
T=G-\{e_1,e_2\}
\]
is a tree and \(|\sigma(e_1)|+|\sigma(e_2)|\le 2n-7\). Then
\[
S(G,\sigma)
=S(T,\sigma)+|\sigma(e_1)|+|\sigma(e_2)|.
\]
By the Compression--Remounting Lemma (Lemma \ref{lem:compression}),
\[
S(T,\sigma)\le M_n.
\]
Hence
\[
S(G,\sigma)\le M_n+2n-7.
\]
Taking the maximum over \(\sigma\) gives the bound.

For sharpness, let \(T\) be a balanced bistar on \(n\) vertices and take a maximum arrangement \(\sigma\) of \(T\), so \(S(T,\sigma)=M_n\). Add two edges from the leaves labeled \(n-2\) and \(n-1\) to the leaf labeled \(2\) (these leaves lie at opposite ends of the bistar, so no multiple edges arise). The two new edges have span sum
\[
|\sigma(2)-\sigma(n-2)|+|\sigma(2)-\sigma(n-1)|
=(n-4)+(n-3)=2n-7.
\]
Deleting them returns to \(T\), so the resulting graph is bicyclic and
\[
S(G)=M_n+2n-7.
\]
This gives the two constructions \(G_n^{(p)}\) and \(G_n^{(q)}\) described in the theorem. For even \(n\), \(p=q\) and the two constructions are isomorphic; for odd \(n\), they are nonisomorphic.
\end{proof}

\begin{corollary}[Extremal graphs]\label{cor:extremal-bicyclic}
For \(n\ge9\), the connected bicyclic graphs attaining \(M_n+2n-7\) are classified as follows:
\begin{enumerate}[leftmargin=2em]
\item if \(n\) is even, there is exactly one extremal graph up to isomorphism, namely \(G_n^{(p)}\);
\item if \(n\) is odd, there are exactly two nonisomorphic extremal graphs, namely \(G_n^{(p)}\) and \(G_n^{(q)}\).
\end{enumerate}
\end{corollary}

\begin{proof}
Suppose \(G\) attains \(M_n+2n-7\), and let \(\sigma\) be a maximum arrangement. In the proof of Theorem \ref{thm:bicyclic-upper}, both inequalities must be equalities:
\[
S(T,\sigma)=M_n,\qquad
|\sigma(e_1)|+|\sigma(e_2)|=2n-7.
\]
By the equality condition of the Compression--Remounting Lemma, \(T\) is a balanced bistar.

Now use the structure of a maximum arrangement of the balanced bistar \(T\). One center occupies label \(1\), the other occupies label \(n\); if the low-end block contains \(r\) leaves, these leaves occupy labels \(2,\dots,r+1\) and are attached to the center at label \(n\), while the high-end leaves occupy labels \(r+2,\dots,n-1\) and are attached to the center at label \(1\). In particular, label \(2\) is a low-end leaf, labels \(n-2,n-1\) are high-end leaves, and all of them are leaves of \(T\).

The two edges \(e_1,e_2\) are non-edges of \(T\). Consider a pair of non-edges of \(T\). If they share an endpoint that carries label \(2\), the span sum is at most
\[
(n-3)+(n-4)=2n-7,
\]
with equality if and only if their other endpoints are the high-end leaves labeled \(n-2,n-1\). By symmetry, the same maximum is attained when the shared endpoint is the high-end leaf labeled \(n-1\) and the other endpoints are the low-end leaves labeled \(2,3\). If the two non-edges do not share an endpoint, their span sum is at most \((n-3)+(n-5)=2n-8<2n-7\). If either non-edge is incident with label \(1\) or label \(n\), the span sum is strictly smaller.

Hence \(|\sigma(e_1)|+|\sigma(e_2)|=2n-7\) forces the endpoint-label pattern
\[
\{2,n-2,n-1\}\quad\text{or}\quad \{2,3,n-1\}.
\]
The second pattern is the reverse labeling of the first. In the first pattern, \(e_1,e_2\) are exactly the two edges from the low-end leaf labeled \(2\) to the high-end leaves labeled \(n-2,n-1\); thus \(G=G_n^{(r)}\) for the corresponding \(r\in\{p,q\}\).

For even \(n\), \(p=q\), so \(G_n^{(p)}=G_n^{(q)}\) and there is one isomorphism class. For odd \(n\), \(p=q+1\), so \(p\ne q\). We show that \(G_n^{(p)}\) and \(G_n^{(q)}\) are nonisomorphic. For \(n\ge9\), we have \(p\ge4\) and \(q\ge3\). Let \(x\) be the vertex labeled \(2\), i.e. the low-end leaf incident with the two added edges. In \(G_n^{(r)}\) (\(r\in\{p,q\}\)), \(d(x)=3\); its two new neighbors are high-end leaves and have degree \(2\); its remaining neighbor is the original center to which \(x\) was attached, whose degree is \(r+1\). Thus the multiset of degrees of the neighbors of \(x\) is
\[
\{r+1,2,2\}.
\]
Since \(p+1,q+1\ge4\), \(x\) is the unique degree-\(3\) vertex having two degree-\(2\) neighbors. Any isomorphism must therefore fix \(x\) and preserve the multiset of degrees of its neighbors. Hence an isomorphism \(G_n^{(p)}\to G_n^{(q)}\) would force
\[
\{p+1,2,2\}=\{q+1,2,2\},
\]
i.e. \(p=q\), contradicting \(p=q+1\). Therefore
\[
G_n^{(p)}\not\cong G_n^{(q)}.
\]
This proves the classification.
\end{proof}

\begin{remark}
The constant \(2n-7\) also holds for \(n=6,7,8\). Exhaustive enumeration of
all connected labeled bicyclic graphs gives
\[
\begin{array}{c|ccc}
n & 6 & 7 & 8\\ \hline
\max S(G) & 24 & 34 & 46
\end{array}
\]
and these values equal \(M_n+2n-7\). The enumeration was performed over all
labeled simple graphs with \(n\) vertices and \(n+1\) edges; isomorphism
classes were identified by canonical labeling, and all vertex orders were
tested for each class. The finite cases are not used in the proof of
Theorem~\ref{thm:bicyclic-upper} for \(n\ge 9\) and are included only for
completeness.

For \(n=6\), the value \(24\) is attained by exactly two nonisomorphic
extremal graphs. Neither is the graph obtained by identifying one vertex of
\(C_3\) with one vertex of \(C_4\), denoted \(C_3\vee_v C_4\), for which
\(S=22\). In the balanced bistar \(B_{2,2}\), an optimal labeling places the
two centers at labels \(1,6\), the low-end leaves at \(2,3\), and the
high-end leaves at \(4,5\); hence the literal construction adding edges
from the leaf labeled \(2\) to the leaves labeled \(4,5\) does apply at
\(n=6\) and yields one of the two extremal graphs. The exceptional feature
at \(n=6\) is only that there is a second nonisomorphic extremal graph, not
a failure of the construction.

For \(n=7\), the maximum \(34\) is attained by three nonisomorphic extremal
graphs. For \(n=8\), there is exactly one extremal isomorphism class. Its core
is \(K_{2,3}\); two leaves are attached to one of the degree-\(2\) vertices of
the core, and the remaining leaf is attached to one of the two degree-\(3\)
vertices. Its attachment pattern agrees with the natural \(n=8\) extension of
\(G_n^{(p)}\), if that notation is extended to this case.

For \(n=4,5\), direct checks give
\[
S(K_4-e)=9=M_4+2\cdot4-6,
\qquad
S(H_5)=16=M_5+2\cdot5-6.
\]
Thus the complete upper bound for small orders is
\[
S(G)\le
\begin{cases}
M_n+2n-7,& n\ge 6,\\
M_n+2n-6,& n=4,5.
\end{cases}
\]
\end{remark}

\section{Bipartite lower bound and complete bipartite graphs}

\begin{lemma}[Edge expectation for bipartite block labelings]\label{lem:bipartite-edge}
Let \(G=(A\sqcup B,E)\) be a bipartite graph with \(|A|=a\), \(|B|=b\), \(a+b=n\). Randomly permute \(A\) into labels \(\{1,\dots,a\}\) and \(B\) into labels \(\{a+1,\dots,n\}\). Then for every edge \(uv\in E(G)\),
\[
\E|\sigma(u)-\sigma(v)|=\frac n2.
\]
\end{lemma}

\begin{proof}
Without loss of generality \(u\in A\) and \(v\in B\). Under a block labeling we always have \(\sigma(v)>\sigma(u)\), and
\[
\E[\sigma(u)]=\frac{a+1}{2},
\qquad
\E[\sigma(v)]=\frac{a+1+n}{2}.
\]
Hence
\[
\E|\sigma(u)-\sigma(v)|
=\E[\sigma(v)-\sigma(u)]
=\frac{a+1+n}{2}-\frac{a+1}{2}
=\frac n2.
\]
\end{proof}

\begin{proof}[Proof of Theorem \ref{thm:bipartite}]
Apply Lemma \ref{lem:bipartite-edge} to \(G\). Since every edge has expected span \(n/2\),
\[
\E_\sigma S(G,\sigma)=m\cdot \frac n2=\frac{mn}{2}.
\]
By the averaging principle,
\[
S(G)\ge \left\lceil \frac{mn}{2}\right\rceil .
\]
\end{proof}

\begin{corollary}[Bipartite bicyclic graphs]\label{cor:bipartite-bicyclic}
If \(G\) is a connected bipartite bicyclic graph on \(n\) vertices, i.e. \(|E(G)|=n+1\), then
\[
\boxed{
S(G)\ge \frac{n(n+1)}2.
}
\]
\end{corollary}

\begin{proof}
Take \(m=n+1\) in Theorem \ref{thm:bipartite}.
\end{proof}

\begin{remark}
The bound is tight. For instance \(K_{2,3}=\ThetaGraph(2,2,2)\) has \(n=5\), \(m=6\), and
\[
S(K_{2,3})=15=\frac{5\cdot 6}{2}.
\]
Putting the two vertices of one bipartition class at positions \(1,2\) and the three vertices of the other at \(3,4,5\) attains this value.
\end{remark}

\begin{theorem}[Exact MaxLA of complete bipartite graphs]\label{thm:KAB}
Let \(a,b\ge 1\) and \(n=a+b\). Then
\[
\boxed{
S(K_{a,b})=\frac{ab(a+b)}{2}=\frac{abn}{2}.
}
\]
In particular, complete bipartite graphs attain the lower bound of Theorem \ref{thm:bipartite}.
\end{theorem}

\begin{proof}
Write \(V=A\sqcup B\) with \(|A|=a\), \(|B|=b\). For any permutation \(\sigma\),
\[
T=\sum_{\{u,v\}\subset V}|\sigma(u)-\sigma(v)|
=\sum_{1\le i<j\le n}(j-i)
=\frac{n(n^2-1)}{6}
\]
is constant. In \(K_{a,b}\) the edge set consists of all \(A\)-\(B\) pairs, so
\[
S(K_{a,b},\sigma)
=
T
-\sum_{\{u,v\}\subset A}|\sigma(u)-\sigma(v)|
-\sum_{\{u,v\}\subset B}|\sigma(u)-\sigma(v)|.
\tag{5}
\]
For \(a\) distinct positions \(x_1<x_2<\cdots<x_a\),
\[
\sum_{i<j}(x_j-x_i)\ge \sum_{i<j}(j-i)
=\frac{a(a^2-1)}{6},
\tag{6}
\]
because \(x_j-x_i\ge j-i\), with equality iff the \(a\) positions are consecutive. Similarly the internal distance sum for \(B\) is at least \(b(b^2-1)/6\). Substituting into (5),
\[
S(K_{a,b},\sigma)
\le
\frac{n(n^2-1)}{6}
-\frac{a(a^2-1)}{6}
-\frac{b(b^2-1)}{6}
=\frac{abn}{2},
\]
where the last equality uses \(n=a+b\). Conversely, placing \(A\) consecutively at \(1,\dots,a\) and \(B\) consecutively at \(a+1,\dots,n\) attains equality. Hence \(S(K_{a,b})=abn/2\).
\end{proof}

\begin{remark}
The exact formula for complete bipartite graphs already appears in an equivalent form in Zündorf's master's thesis \cite{Zuendorf2022} (in terms of \(\ell,r,|V|\)).
\end{remark}

\begin{proposition}[Biregular bipartite graphs attain the lower bound]\label{prop:biregular}
Let \(G=(A\sqcup B,E)\) be a connected bipartite graph with \(|A|=a\), \(|B|=b\), \(n=a+b\) and \(m=|E|\). Suppose every vertex of \(A\) has degree \(d_A\) and every vertex of \(B\) has degree \(d_B\) (i.e. \(G\) is biregular). Then every bipartite block arrangement \(\sigma\) satisfies
\[
S(G,\sigma)=\frac{mn}{2}.
\]
Hence
\[
S(G)=\frac{mn}{2}=\left\lceil\frac{mn}{2}\right\rceil,
\]
attaining the lower bound of Theorem \ref{thm:bipartite}.
\end{proposition}

\begin{proof}
By the handshake lemma, \(d_Aa=d_Bb=m\). Note that \(mn=m(a+b)\) is even: if \(m\) is even this is clear; if \(m\) is odd then \(d_A,a,d_B,b\) are all odd, so \(a+b\) is even. Hence \(mn/2\) is an integer.

Under a bipartite block arrangement, every edge \(uv\) with \(u\in A, v\in B\) satisfies \(\sigma(v)>\sigma(u)\), so
\[
S(G,\sigma)
=
\sum_{v\in B}d_B\sigma(v)
-\sum_{u\in A}d_A\sigma(u).
\]
Using \(\sum_{u\in A}\sigma(u)=a(a+1)/2\) and
\[
\sum_{v\in B}\sigma(v)=\frac{n(n+1)}2-\frac{a(a+1)}2,
\]
we obtain
\[
\begin{aligned}
S(G,\sigma)
&=
\frac{m}{b}\left(\frac{n(n+1)}2-\frac{a(a+1)}2\right)
-\frac{m}{a}\cdot\frac{a(a+1)}2\\
&=
\frac{m}{2b}\bigl[n(n+1)-a(a+1)-b(a+1)\bigr]\\
&=
\frac{m}{2b}\bigl[n(n+1)-(a+b)(a+1)\bigr]\\
&=
\frac{mn}{2b}(n-a)
=
\frac{mn}{2}.
\end{aligned}
\]
This is independent of the arrangement within blocks. By Theorem \ref{thm:bipartite}, \(S(G)\ge\lceil mn/2\rceil=mn/2\), so equality holds.
\end{proof}

\begin{remark}
Proposition \ref{prop:biregular} unifies several equality families: complete bipartite graphs \(K_{a,b}\) (Theorem \ref{thm:KAB}), stars \(K_{1,n-1}\) (Corollary \ref{cor:star}), even cycles \(C_{2k}\), arbitrary \(d\)-regular bipartite graphs, and \(K_{2,3}\)-type bipartite bicyclic graphs. Even cycles were already covered by the unicyclic lower bound \(\lfloor n^2/2\rfloor\) in \cite{Xu2026}.
\end{remark}

\begin{corollary}[Stars]\label{cor:star}
For \(n\ge 2\),
\[
\boxed{
S(K_{1,n-1})=\frac{n(n-1)}2.
}
\]
\end{corollary}

\begin{proof}
Take \(a=1\), \(b=n-1\) in Theorem \ref{thm:KAB}.
\end{proof}

\begin{remark}
An optimal arrangement puts the center of the star at position \(1\) and all leaves at \(2,\dots,n\) (or the center at \(n\) and the leaves at \(1,\dots,n-1\)); the edge spans sum to
\[
1+2+\cdots+(n-1)=\frac{n(n-1)}2.
\]
\end{remark}

\begin{theorem}[Exact MaxLA of complete multipartite graphs]\label{thm:Kmultipartite}
Let \(k\ge 2\), \(a_1,\dots,a_k\ge 1\), \(n=a_1+\cdots+a_k\). Then
\[
\boxed{
S(K_{a_1,\dots,a_k})
=
\frac{n(n^2-1)}6
-\sum_{i=1}^k \frac{a_i(a_i^2-1)}6.
}
\]
In particular, for \(k=2\) with \(a_1=a\), \(a_2=b\),
\[
S(K_{a,b})=\frac{ab(a+b)}2.
\]
\end{theorem}

\begin{proof}
Write \(V=V_1\sqcup\cdots\sqcup V_k\), \(|V_i|=a_i\). The edge set consists of all vertex pairs in different parts, so for any permutation \(\sigma\),
\[
S(K_{a_1,\dots,a_k},\sigma)
=
T
-\sum_{i=1}^k
\sum_{\{u,v\}\subset V_i}|\sigma(u)-\sigma(v)|,
\]
where \(T=\frac{n(n^2-1)}6\). Each internal sum is at least \(\frac{a_i(a_i^2-1)}6\), with equality iff the positions of \(V_i\) are consecutive. Hence the upper bound follows. Conversely, placing each \(V_i\) consecutively in a block attains equality. This proves the formula.
\end{proof}

\begin{remark}
The formula is the standard multipartite extension of the complete bipartite formula of Zündorf \cite{Zuendorf2022}; we state it explicitly with a complete proof.
\end{remark}

\begin{remark}
When \(k=2\), Theorem \ref{thm:Kmultipartite} reduces to Theorem \ref{thm:KAB}. When some \(a_i=1\), its internal distance sum is \(0\), corresponding to stars or complete multipartite graphs with a singleton part.
\end{remark}

\begin{remark}
For \(k\ge 3\), complete multipartite graphs are generally not bipartite, so Theorem \ref{thm:bipartite} does not apply. For example \(K_3=K_{1,1,1}\) has \(n=3\), \(|E|=3\), and
\[
S(K_3)=\frac{3(3^2-1)}6=4<5=\left\lceil\frac{3\cdot 3}{2}\right\rceil .
\]
\end{remark}

\section{Lower bound for graphs with exactly one odd cycle}

\begin{proof}[Proof of Theorem \ref{thm:one-odd}]
Let \(C\) be the unique odd cycle of \(G\). Choose a maximum-degree vertex \(u\) on \(C\), and let \(v,w\) be its two neighbors on \(C\), ordered so that \(d_G(v)\le d_G(w)\).

Delete the edge \(uv\) to obtain \(H=G-uv\). Since the unique odd cycle is destroyed and all other cycles are even, \(H\) is a connected bipartite graph. Let
\[
V(H)=A\sqcup B,\qquad u,v\in A,\quad w\in B.
\]
Set \(a=|A|\), \(b=|B|\), \(a+b=n\). Fix the three labels
\[
\sigma(u)=1,\qquad \sigma(v)=a,\qquad \sigma(w)=n,
\]
and randomly permute \(A\setminus\{u,v\}\) into \(\{2,\dots,a-1\}\) and \(B\setminus\{w\}\) into \(\{a+1,\dots,n-1\}\).

Set
\[
\mu_A=\frac{a+1}{2},\qquad
\mu_B=\frac{a+n}{2}.
\]
Then \(\mu_B-\mu_A=\frac{n-1}{2}\). The deviations of the three fixed vertices are
\[
\delta_u=\frac{1-a}{2},\qquad
\delta_v=\frac{a-1}{2},\qquad
\delta_w=\frac b2.
\]
For an edge \(xy\) of \(H\) with \(x\in A\), \(y\in B\),
\[
\E|\sigma(x)-\sigma(y)|
=
\frac{n-1}{2}
-\delta_x\ind_{\{x\text{ fixed}\}}
+\delta_y\ind_{\{y\text{ fixed}\}}.
\]
Summing over all edges of \(H\),
\[
\E S(H,\sigma)
=
|E(H)|\frac{n-1}{2}
-\delta_u d_H(u)-\delta_v d_H(v)+\delta_w d_H(w).
\]
The extra edge \(uv\) of \(G\) has fixed span \(a-1\). Using \(d_H(u)=d_G(u)-1\), \(d_H(v)=d_G(v)-1\), \(d_H(w)=d_G(w)\), we obtain
\[
\boxed{
\E S(G,\sigma)
=
|E(H)|\frac{n-1}{2}
+(a-1)
+\frac{(a-1)\bigl(d_G(u)-d_G(v)\bigr)+b\,d_G(w)}2.
}
\tag{7}
\]
Since \(u\) is a maximum-degree vertex on the odd cycle, \(d_G(u)\ge d_G(v)\), and since \(w\) is on the odd cycle, \(d_G(w)\ge 2\). Hence the correction term is nonnegative:
\[
(a-1)\bigl(d_G(u)-d_G(v)\bigr)+b\,d_G(w)\ge 2b.
\]
Therefore
\[
\E S(G,\sigma)
\ge
|E(H)|\frac{n-1}{2}+n-1
=
\frac{(m-1)(n-1)}2+n-1.
\]
By the averaging principle,
\[
S(G)\ge
\left\lceil
\frac{(m-1)(n-1)}2+n-1
\right\rceil .
\]
\end{proof}

\begin{remark}[Equality condition for the averaged lower bound]\label{rem:equality-odd}
With the notation above,
\[
\E S(G,\sigma)
=
\frac{(m-1)(n-1)}2+n-1
+\frac{(a-1)\bigl(d_G(u)-d_G(v)\bigr)+b\bigl(d_G(w)-2\bigr)}2.
\]
Thus the average equals the unrounded expression
\[
\frac{(m-1)(n-1)}2+n-1
\]
when \(d_G(u)=d_G(v)\) and \(d_G(w)=2\). If this expression is an integer, as happens for the single odd cycle \(C_n\), then the averaged value meets the lower bound in Theorem \ref{thm:one-odd}. If \(d_G(w)\ge3\) or \(d_G(u)>d_G(v)\), the correction term is positive; this explains why the general bound need not be tight for \(G_6,G_7\).
\end{remark}

\section{Exact MaxLA of the bicyclic graph \(H_n=\ThetaGraph(1,2,n-2)\)}

\begin{definition}\label{def:Hn}
For \(n\ge 4\), let
\[
H_n=\ThetaGraph(1,2,n-2),
\]
i.e. take three \(x\)-\(y\) paths of lengths \(1,2,n-2\). Equivalently, \(H_n\) is obtained from \(C_n\) by adding a chord of distance \(2\). It has \(n\) vertices. Denote the internal vertex of the length-2 path by \(z\), and the long path by
\[
x=v_0,v_1,\dots,v_{n-2}=y.
\]
\end{definition}

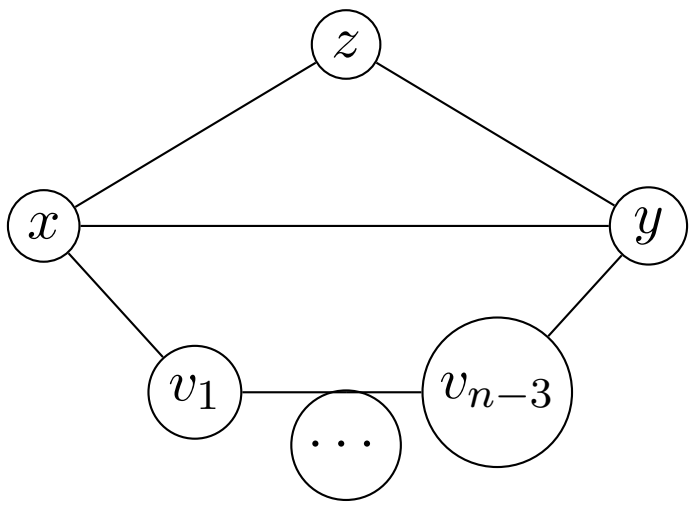
\begin{figure}[htbp]
\centering
\begin{tikzpicture}[scale=1.0, every node/.style={circle,draw,inner sep=2pt}]
\node (x) at (0,0) {$x$};
\node (y) at (4,0) {$y$};
\node (z) at (2,1.2) {$z$};
\node (v1) at (1,-1.1) {$v_1$};
\node (vk) at (3,-1.1) {$v_{n-3}$};
\coordinate (mid) at (2,-1.1);
\draw (x)--(y);
\draw (x)--(z)--(y);
\draw (x)--(v1);
\draw (v1)--(mid);
\draw (mid)--(vk);
\draw (vk)--(y);
\node at (2,-1.45) {$\cdots$};
\end{tikzpicture}
\caption{The graph \(H_n=\ThetaGraph(1,2,n-2)\): three \(x\)-\(y\) paths of lengths \(1,2,n-2\).}
\label{fig:Hn}
\end{figure}

\begin{lemma}[Cut-wise upper bound]\label{lem:Hn-cut}
For any permutation \(\sigma\) of \(H_n=\ThetaGraph(1,2,n-2)\) and any \(1\le t\le n-1\),
\[
c_t\le \min\{n,\;2t+1,\;2(n-t)+1\}.
\tag{8}
\]
\end{lemma}

\begin{proof}
The graph has \(n+1\) edges and contains the triangle \(xyz\), so any cut has at most \(n\) edges: \(c_t\le n\). Consider the prefix side \(S_t\) of size \(t\). Since \(x,y\) have degree \(3\) and all other vertices have degree \(2\), the degree sum of \(S_t\) is at most \(2t+2\). If \(S_t\) contains both \(x\) and \(y\), then it contains the internal edge \(xy\), so at most \((2t+2)-2=2t\) edges cross the cut; otherwise at most \(2t+1\) edges cross. Hence \(c_t\le 2t+1\). Applying the same argument to the complement \(V\setminus S_t\) gives \(c_t\le 2(n-t)+1\). Combining this with \(c_t\le n\) yields (8).
\end{proof}

\begin{lemma}[Central three-term bound for even \(H_n\)]\label{lem:Hn-central}
Let \(n=2p\ge4\). For any permutation \(\sigma\) of \(H_n=\ThetaGraph(1,2,n-2)\),
\[
c_{p-1}+c_p+c_{p+1}\le 3n-3.
\]
\end{lemma}

\begin{proof}
By (8), \(c_{p-1}\le n-1\), \(c_p\le n\), \(c_{p+1}\le n-1\). If \(c_p\le n-1\), then the three-term sum is at most \((n-1)+(n-1)+(n-1)=3n-3\).

Otherwise \(c_p=n\). Then the first \(p\) vertices form one side of a maximum cut of \(H_n\). Since \(H_n\) has \(n+1\) edges and contains a triangle, a maximum cut has exactly \(n\) edges, i.e. exactly one edge is not cut. The triangle must supply that edge, and all long-path edges are cut. When \(n\) is even, the long path has even length \(n-2\), so \(x,y\) are in the same part; the uncut triangle edge is \(xy\), and \(z\) is on the other side. Hence the two parts of the maximum cut are unique up to exchange:
\[
A=\{v_{2j}:0\le j\le p-1\},\qquad
B=\{z\}\cup\{v_{2j-1}:1\le j\le p-1\},
\]
with \(|A|=|B|=p\). Here \(v_0=x\) and \(v_{n-2}=v_{2p-2}=y\). In \(B\) every vertex has degree \(2\); in \(A\), \(xy\) is the only internal edge and \(x,y\) have degree \(3\), other vertices degree \(2\).

If the first \(p\) positions are \(A\), adding a \(B\)-vertex decreases the cut by \(2\), so \(c_{p+1}=n-2\). Deleting a vertex of \(A\) loses \(2\) if it is an ordinary degree-2 vertex, and loses \(1\) net if it is \(x\) or \(y\) (the internal edge \(xy\) becomes crossing). Thus \(c_{p-1}\le n-1\), and \(c_{p-1}+c_{p+1}\le 2n-3\). If the first \(p\) positions are \(B\), then deleting a \(B\)-vertex loses \(2\), while adding an ordinary \(A\)-vertex loses \(2\) and adding \(x\) or \(y\) loses \(1\) net; hence again
\[
c_{p-1}+c_{p+1}\le (n-2)+(n-1)=2n-3.
\]
In either case,
\[
c_{p-1}+c_p+c_{p+1}\le (2n-3)+n=3n-3.
\]
\end{proof}

\begin{theorem}[Exact MaxLA of \(H_n\)]\label{thm:Hn}
For \(n\ge 4\),
\[
\boxed{
S(H_n)=
\begin{cases}
\dfrac{n^2-1}{2}+n-1,& n\text{ odd},\\[6pt]
\dfrac{n^2}{2}+n-3,& n\text{ even}.
\end{cases}}
\]
Equivalently,
\[
\boxed{
S(H_n)=\left\lfloor\frac{n^2}{2}\right\rfloor+n-1-2\ind_{\{n\text{ even}\}}.
}
\]
\end{theorem}

\begin{proof}
Using the prefix cut notation and the cut decomposition (C),
\[
S(H_n,\sigma)=\sum_{t=1}^{n-1}c_t(\sigma).
\]

\medskip
\noindent\textbf{Step 1: cut-wise upper bound.}
By Lemma \ref{lem:Hn-cut}, \(c_t\le \min\{n,2t+1,2(n-t)+1\}\).

\medskip
\noindent\textbf{Step 2: odd construction.}
Let \(n=2p+1\). Put
\[
\sigma(v_{2j-2})=j\quad(1\le j\le p),\qquad
\sigma(v_{2j-1})=n-j\quad(1\le j\le p-1),
\]
and \(\sigma(v_{2p-1})=n\), \(\sigma(z)=p+1\). The cut sequence is
\[
3,5,7,\dots,n,n,\dots,7,5,3,
\]
i.e.
\[
c_t=
\begin{cases}
2t+1,&1\le t\le p,\\
2(n-t)+1,&p+1\le t\le 2p.
\end{cases}
\]
Each term attains the upper bound (8). Thus
\[
S(H_n)=2\sum_{j=1}^{p}(2j+1)=2p(p+2).
\]
Substituting \(n=2p+1\) gives
\[
S(H_n)=\frac{n^2-1}{2}+n-1.
\]

\medskip
\noindent\textbf{Step 3: even construction.}
Let \(n=2p\), \(p\ge 2\). Put
\[
\sigma(v_{2j-2})=j\quad(1\le j\le p-1),\qquad
\sigma(v_{2j-1})=n-j\quad(1\le j\le p-1),
\]
and \(\sigma(v_{2p-2})=n\), \(\sigma(z)=p\). The cut sequence is
\[
3,5,\dots,n-3,\; n-1,\; n-1,\; n-1,\; n-3,\dots,5,3,
\]
i.e.
\[
c_t=
\begin{cases}
2t+1,&1\le t\le p-2,\\
n-1,&t=p-1,p,p+1,\\
2(n-t)+1,&p+2\le t\le 2p-1.
\end{cases}
\]
Hence
\[
S(H_n)=2\sum_{j=1}^{p-2}(2j+1)+3(n-1)=2p(p-2)+3(2p-1)=2p^2+2p-3.
\]
Substituting \(n=2p\) gives
\[
S(H_n)=\frac{n^2}{2}+n-3.
\]

\medskip
\noindent\textbf{Step 4: upper bound in the even case.}
By Lemma \ref{lem:Hn-central}, \(c_{p-1}+c_p+c_{p+1}\le 3n-3\). The remaining cuts are bounded by (8), so
\[
S(H_n)\le
2\sum_{t=1}^{p-2}(2t+1)+3n-3
=\frac{n^2}{2}+n-3.
\]
The even construction attains this value. Thus the theorem follows.
\end{proof}

\begin{remark}
Small-scale check: \(H_4\) is \(K_4\) minus an edge, \(S(H_4)=9\); \(H_5\) has exact value \(16\). Both agree with Theorem \ref{thm:Hn}.
\end{remark}

\begin{corollary}
The correction term of \(H_n\) is linear in \(n\):
\[
S(H_n)-\left\lfloor\frac{n^2}{2}\right\rfloor
=
n-1-2\ind_{\{n\text{ even}\}}.
\]
Hence \(H_n\) is not an extremal graph for the bicyclic lower bound.
\end{corollary}

\section{Exact values for selected bicyclic families}

This section collects exact values for several bicyclic families. Some have exactly one odd cycle (\(G_6\), \(G_7\)), some have two odd cycles (\(D(3,3,1)\), \(C_3\vee C_3\)), and some are bipartite.

We first list all connected bicyclic graphs on \(n=5\) vertices as a small-scale check.

\begin{table}[htbp]
\centering
\small
\begin{tabular}{llc}
\toprule
Type & Description & \(S(G)\)\\
\midrule
\(\ThetaGraph(2,2,2)=K_{2,3}\) & paths of lengths \(2,2,2\), bipartite & \(15\)\\
\(\ThetaGraph(1,2,3)=H_5\) & paths of lengths \(1,2,3\), two odd cycles & \(16\)\\
figure-eight & two triangles sharing a vertex & \(14\)\\
\(\ThetaGraph(1,2,2)+\)leaf (at degree-3) & leaf at shared-edge endpoint & \(15\)\\
\(\ThetaGraph(1,2,2)+\)leaf (at degree-2) & leaf at non-shared vertex & \(15\)\\
\bottomrule
\end{tabular}
\caption{All five connected bicyclic graphs on \(n=5\), \(m=6\), and their exact MaxLA.}
\label{tab:n5-bicyclic}
\end{table}

\begin{remark}
In Table \ref{tab:n5-bicyclic} the minimum is \(14\), attained by the figure-eight graph (two triangles sharing a vertex); the minimum among bipartite bicyclic graphs is \(15\), attained by \(K_{2,3}\). Example arrangements attaining the values:
\begin{itemize}[leftmargin=2em]
\item figure-eight: shared vertex \(c=1\), the remaining vertices of the two triangles placed at \(2,5\) and \(3,4\), i.e. \(\sigma=(c,a,b,d,e)=(1,2,5,3,4)\), giving \(S=14\);
\item \(\ThetaGraph(1,2,2)+\)leaf at a degree-3 vertex: shared edge endpoints \(1,2\), leaf \(5\) adjacent to \(1\), arrangement \(\sigma(1)=1,\sigma(2)=5,\sigma(5)=4,\sigma(3)=2,\sigma(4)=3\), giving \(S=15\);
\item \(\ThetaGraph(1,2,2)+\)leaf at a degree-2 vertex: shared edge endpoints \(1,2\), degree-2 vertex \(3\) adjacent to leaf \(5\), arrangement \(\sigma(1)=1,\sigma(3)=5,\sigma(2)=2,\sigma(5)=3,\sigma(4)=4\), giving \(S=15\).
\end{itemize}
For \(n=5\) no bicyclic graph has exactly one odd cycle: a bicyclic graph is either bipartite (e.g. \(K_{2,3}\)) or contains two odd cycles (e.g. \(H_5\), the figure-eight, and the two graphs above).
\end{remark}

\begin{proposition}[Exact MaxLA of figure-eight bicyclic graphs]\label{prop:fig8}
Let \(F_{a,b}=C_a\vee_v C_b\) be the bicyclic graph formed by two cycles \(C_a,C_b\) sharing exactly one vertex \(v\), with \(a,b\ge 3\). Write \(n=a+b-1\). Then
\[
\boxed{
S(F_{a,b})=
\begin{cases}
\dfrac{(n-1)(n+3)}2, & a,b\text{ both even},\\[6pt]
\dfrac{n^2}{2}+n-2, & a,b\text{ of opposite parity},\\[6pt]
\dfrac{n^2+2n-7}{2}, & a,b\text{ both odd}.
\end{cases}}
\]
\end{proposition}

\begin{proof}
Let \(K=\lceil n/2\rceil\). By the cut decomposition (C),
\[
S(F_{a,b},\sigma)=\sum_{t=1}^{n-1}c_t,
\]
where \(c_t\) is the size of the \(t\)-th prefix cut. Since all vertices except \(v\) have degree \(2\) and \(d(v)=4\),
\[
|\delta(S)|\le
\begin{cases}
\min\{2|S|+2,\;2(n-|S|)\},& v\in S,\\[4pt]
\min\{2|S|,\;2(n-|S|)+2\},& v\notin S.
\end{cases}
\tag{9}
\]
We treat the three cases.

\medskip
\noindent\textbf{Case 1: \(a,b\) both even.} Then \(n=2K-1\). Let \(p=\sigma(v)\). By (9), splitting at \(p\) and \(K\) gives
\[
\sum_{t=1}^{n-1}c_t\le 2K^2-2.
\]
Indeed, if \(p\le K\),
\[
\sum_{t=1}^{n-1}c_t
\le \sum_{t=1}^{p-1}2t
+\sum_{t=p}^{K-1}(2t+2)
+\sum_{t=K}^{2K-2}2(2K-1-t)
=2K^2-2p
\le 2K^2-2,
\]
and if \(p\ge K+1\), setting \(s=p-K\),
\[
\sum_{t=1}^{n-1}c_t
\le \sum_{t=1}^{K-1}2t
+\sum_{t=K}^{p-1}\bigl(2(2K-1-t)+2\bigr)
+\sum_{t=p}^{2K-2}2(2K-1-t)
=2K^2-2K+2s
\le 2K^2-2.
\]
For the construction, take a bipartition \(P\sqcup Q\) with \(v\in P\),
\[
|P|=K-1,\qquad |Q|=K,
\]
and place \(v\) at position \(1\), \(P\setminus\{v\}\) at \(2,\dots,K-1\), and \(Q\) at \(K,\dots,n\). The cut sequence is
\[
c_t=
\begin{cases}
2t+2,&1\le t\le K-1,\\
2(n-t),&K\le t\le n-1,
\end{cases}
\]
and
\[
S(F_{a,b})
=\sum_{t=1}^{K-1}(2t+2)+\sum_{t=K}^{2K-2}2(2K-1-t)
=2K^2-2
=\frac{(n-1)(n+3)}2.
\]

\medskip
\noindent\textbf{Case 2: \(a,b\) of opposite parity.} Let the odd cycle have length \(2r+1\) and the even cycle length \(2s\). Then
\[
n=2(r+s)=2K,\qquad K=r+s.
\]
Write the odd cycle as
\[
v,x_1,x_2,\dots,x_{2r},v,
\]
and the even cycle as
\[
v,y_1,y_2,\dots,y_{2s-1},v.
\]
Define
\[
J=\{v\}\cup\{x_{2i}:1\le i\le r-1\}
\cup\{y_{2j}:1\le j\le s-1\},
\]
which has size \(r+s-1=K-1\) and is an independent set containing \(v\). Also define
\[
I=\{x_{2i-1}:1\le i\le r\}
\cup\{y_{2j-1}:1\le j\le s\},
\]
which has size \(r+s=K\) and is an independent set not containing \(v\).

Construction: put \(v\) at position \(1\), \(J\setminus\{v\}\) at \(2,\dots,K-1\), the remaining odd-cycle vertex \(x_{2r}\) at \(K\), and \(I\) at \(K+1,\dots,2K\). Then:
\begin{itemize}[leftmargin=2em]
\item for \(1\le t\le K-1\), \(S_t\subseteq J\) contains \(v\) and \(J\) is independent, so \(c_t=2t+2\);
\item for \(t=K\), \(S_K=J\cup\{x_{2r}\}\) and its complement is \(I\), independent and not containing \(v\), so \(c_K=2|I|=2K\);
\item for \(K+1\le t\le 2K-1\), the complement is a subset of \(I\), still independent, so \(c_t=2(n-t)\).
\end{itemize}
Thus
\[
S(F_{a,b})
=\sum_{t=1}^{K-1}(2t+2)+2K+\sum_{t=K+1}^{2K-1}2(2K-t)
=2K^2+2K-2
=\frac{n^2}{2}+n-2.
\]

For the upper bound, let \(p=\sigma(v)\). If \(p\le K\),
\[
\sum_{t=1}^{2K-1}c_t
\le 2K^2+2K-2p
\le 2K^2+2K-2.
\]
If \(p\ge K+1\), then by (9),
\[
\sum_{t=1}^{2K-1}c_t
\le 2K^2+2p-2K.
\]
The graph has \(2K+1\) edges and maximum cut \(2K\), so \(c_t\le 2K\) for all \(t\). When \(p\ge K+1\), the small side of cut \(K\) does not contain \(v\). Using only the \(2(n-|S|)+2\) branch of (9) would give \(c_K\le 2K+2\), but the \(2|S|\) branch of the same inequality (equivalently, the maximum-cut bound) gives \(c_K\le 2K\), so at least \(2\) is lost. Hence
\[
\sum_{t=1}^{2K-1}c_t
\le 2K^2+2p-2K-2
\le 2K^2+2K-2.
\]
Thus \(S(F_{a,b})=\frac{n^2}{2}+n-2\).

\medskip
\noindent\textbf{Case 3: \(a,b\) both odd.} Let the two odd cycles have lengths \(2r+1\) and \(2s+1\). Then
\[
n=2(r+s)+1=2K-1,\qquad K=r+s+1.
\]
Write the two odd cycles as
\[
v,x_1,x_2,\dots,x_{2r},v,
\qquad
v,y_1,y_2,\dots,y_{2s},v.
\]
Define
\[
J_0=\{v\}\cup\{x_{2i}:1\le i\le r-1\}
\cup\{y_{2j}:1\le j\le s-1\},
\]
of size \(r+s-1=K-2\), an independent set containing \(v\), and
\[
I_0=\{x_{2i-1}:1\le i\le r\}
\cup\{y_{2j-1}:1\le j\le s\},
\]
of size \(r+s=K-1\), an independent set not containing \(v\). Put
\[
u=x_{2r},\qquad w=y_{2s}.
\]
Construction: put \(v\) at position \(1\), \(J_0\setminus\{v\}\) at \(2,\dots,K-2\), \(u\) at \(K-1\), \(w\) at \(K\), and \(I_0\) at \(K+1,\dots,2K-1\). Then:
\begin{itemize}[leftmargin=2em]
\item for \(1\le t\le K-2\), \(c_t=2t+2\);
\item for \(t=K-1\), \(S_{K-1}=J_0\cup\{u\}\) has exactly one internal edge \(uv\) and degree sum \(4+2(K-2)=2K\), so \(c_{K-1}=2K-2\);
\item for \(t=K\), \(S_K=J_0\cup\{u,w\}\) with complement \(I_0\), independent and not containing \(v\), so \(c_K=2|I_0|=2(K-1)\);
\item for \(K+1\le t\le 2K-2\), the complement is a subset of \(I_0\), so \(c_t=2(n-t)\).
\end{itemize}
Thus
\[
S(F_{a,b})
=\sum_{t=1}^{K-2}(2t+2)+(2K-2)+2\sum_{t=K}^{2K-2}(2K-1-t)
=2K^2-4
=\frac{n^2+2n-7}{2}.
\]

For the upper bound, let \(p=\sigma(v)\). If \(p\le K\),
\[
\sum_{t=1}^{2K-2}c_t
\le 2K^2-2-2(p-1).
\]
If \(p\ge2\), this is at most \(2K^2-4\). If \(p=1\), reaching \(2K^2-2\) would require equality \(c_{K-1}=2K\), i.e. \(S_{K-1}\) would be an independent set containing \(v\) of size \(K-1\). But for two odd cycles sharing \(v\), the largest independent set containing \(v\) has size \(1+(r-1)+(s-1)=K-2\), contradiction. So at least \(2\) is lost and the sum is at most \(2K^2-4\). The case \(p\ge K+1\) is symmetric, using that the largest independent set not containing \(v\) has size \(r+s=K-1\). Hence \(S(F_{a,b})=2K^2-4=\frac{n^2+2n-7}{2}\).
\end{proof}

\begin{remark}
Small-scale check: \(C_3\vee C_3\) (\(n=5\)) gives \(14\); \(G_6=C_3\vee C_4\) (\(n=6\)) gives \(22\); \(C_4\vee C_4\) (\(n=7\)) gives \(30\). These correspond to the both-odd, mixed and both-even cases respectively.
\end{remark}

\begin{proposition}[Smallest bicyclic graph with exactly one odd cycle]\label{prop:n6}
Let \(G_6\) be the bicyclic graph obtained by gluing a triangle \(C_3\) and a \(4\)-cycle \(C_4\) at a single vertex \(c\). Then
\[
S(G_6)=22.
\]
The general lower bound \(n(n+1)/2-1\) at \(n=6\) gives \(20\), so the bound is not tight at the smallest order.
\end{proposition}

\begin{proof}
There are \(6=3+4-1\) vertices and \(7=n+1\) edges. Triangle vertices are \(c,a,b\); \(4\)-cycle vertices are \(c,d,e,f\).

For the lower bound, take
\[
\sigma(c)=1,\quad
\sigma(e)=2,\quad
\sigma(a)=3,\quad
\sigma(d)=4,\quad
\sigma(f)=5,\quad
\sigma(b)=6.
\]
The edge set is \(ca,cb,ab,cd,de,ef,fc\), with spans
\[
\begin{aligned}
|ca|&=2, &|cb|&=5, &|ab|&=3,\\
|cd|&=3, &|de|&=2, &|ef|&=3,\\
|fc|&=4.
\end{aligned}
\]
The sum is \(22\), so \(S(G_6)\ge 22\).

For the upper bound, let \(c_t\) be the size of the \(t\)-th prefix cut as in (C). Then
\[
S(G_6,\sigma)=\sum_{t=1}^{5}c_t.
\]
By reversing symmetry, only the position of \(c\) at \(1,2,3\) matters. All vertices except \(c\) have degree \(2\) and \(d(c)=4\). The cut size equals the degree sum of the smaller side minus twice its internal edges. We obtain:
\[
\begin{array}{c|ccccc|c}
\text{position of }c & c_1&c_2&c_3&c_4&c_5&\text{upper bound on }\sum_{t=1}^5c_t\\ \hline
1 & 4&6&6&4&2&22\\
2 & 2&6&6&4&2&20\\
3 & 2&4&6&4&2&18
\end{array}
\]
The entry \(c_2\le 6\) in the first row follows because the complement of the cut contains four non-\(c\) vertices with degree sum \(8\), and any four vertices of the non-\(c\) subgraph (which consists of edge \(ab\) and path \(d-e-f\)) contain at least one internal edge. The other entries follow similarly. Hence \(S(G_6,\sigma)\le 22\) for every \(\sigma\), and \(S(G_6)=22\).
\end{proof}

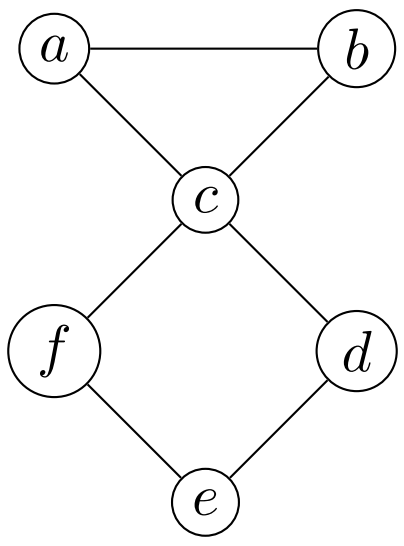
\begin{figure}[htbp]
\centering
\begin{tikzpicture}[scale=1.0, every node/.style={circle,draw,inner sep=2pt}]
\node (c) at (0,0) {$c$};
\node (a) at (-1,1) {$a$};
\node (b) at (1,1) {$b$};
\node (d) at (1,-1) {$d$};
\node (e) at (0,-2) {$e$};
\node (f) at (-1,-1) {$f$};
\draw (c)--(a)--(b)--(c);
\draw (c)--(d)--(e)--(f)--(c);
\end{tikzpicture}
\caption{\(G_6=C_3\vee C_4\): a triangle and a \(4\)-cycle sharing vertex \(c\).}
\label{fig:G6}
\end{figure}

\begin{remark}
Up to isomorphism, \(C_3\vee C_4\) is the unique bicyclic graph with exactly one odd cycle at \(n=6\). Hence \(\min S=22\), while the general lower bound is \(20\).
\end{remark}

\begin{proposition}[Dumbbell example \(D(3,3,1)\)]\label{prop:d331}
Let \(D(3,3,1)\) be the graph formed by two triangles connected by a bridge edge. Then \(D(3,3,1)\) is a bicyclic graph on \(n=6\), \(m=7\) with two odd cycles, and
\[
\boxed{
S(D(3,3,1))=21.
}
\]
Since \(D(3,3,1)\) has two odd cycles, Theorem \ref{thm:one-odd} does not apply; we record \(S(D(3,3,1))=21\) for comparison with the dumbbell family.
\end{proposition}

\begin{proof}
Let the two triangles be \(u,p,q\) and \(w,r,s\), with bridge \(uw\).

For the lower bound, take
\[
\sigma(u)=1,\quad
\sigma(r)=2,\quad
\sigma(s)=3,\quad
\sigma(p)=4,\quad
\sigma(q)=5,\quad
\sigma(w)=6.
\]
The edge set is \(up,uq,pq,uw,wr,ws,rs\), with spans
\[
|up|=3,\ |uq|=4,\ |pq|=1,\ |uw|=5,\ |wr|=4,\ |ws|=3,\ |rs|=1,
\]
summing to \(21\).

For the upper bound, let \(c_t\) be the size of the \(t\)-th prefix cut as in (C). The graph has maximum degree \(3\) (at \(u,w\)), all other degrees are \(2\), and maximum cut \(5\) (each triangle contributes \(2\), the bridge contributes \(1\)). Then
\begin{itemize}[leftmargin=2em]
\item \(c_1\le 3\);
\item \(c_2\le 5\) (if the smaller side does not contain both \(u,w\), degree sum is at most \(5\); if it does, the bridge is internal and the cut is at most \(6-2=4\));
\item \(c_3\le 5\) (max cut);
\item \(c_4\le 5\), \(c_5\le 3\) by complement symmetry.
\end{itemize}
Hence \(S(D(3,3,1),\sigma)\le 3+5+5+5+3=21\), and the result follows.
\end{proof}

\begin{proposition}[Bridged example for \(n=7\)]\label{prop:n7}
Let \(G_7\) be the graph formed by connecting a triangle \(C_3\) and a \(4\)-cycle \(C_4\) by a bridge edge; equivalently \(G_7=D(3,4,1)\). Then \(G_7\) is a bicyclic graph on \(n=7\), \(m=8\) with exactly one odd cycle, and
\[
\boxed{
S(G_7)=30.
}
\]
The general lower bound \(n(n+1)/2-1=27\) is not tight for \(n=7\).
\end{proposition}

\begin{proof}
Take triangle \(C_3=a-b-c-a\), \(4\)-cycle \(C_4=d-e-f-g-d\), and bridge \(cd\). There are \(7\) vertices and \(3+4+1=8=n+1\) edges.

For the lower bound, take
\[
\sigma(d)=1,\quad
\sigma(a)=2,\quad
\sigma(f)=3,\quad
\sigma(b)=4,\quad
\sigma(e)=5,\quad
\sigma(g)=6,\quad
\sigma(c)=7.
\]
The edge set is \(ca,cb,ab,cd,de,ef,fg,gd\), with spans
\[
\begin{aligned}
|cd|&=6, &|de|&=4, &|dg|&=5,\\
|ca|&=5, &|cb|&=3, &|ab|&=2,\\
|ef|&=2, &|fg|&=3,
\end{aligned}
\]
summing to \(30\).

For the upper bound, let \(c_t\) be the size of the \(t\)-th prefix cut as in (C). The graph has maximum degree \(3\) (at \(c,d\)), other degrees \(2\). Then:
\begin{itemize}[leftmargin=2em]
\item \(c_1\le 3\);
\item \(c_2\le 5\) (if \(c,d\) are both on the smaller side, the bridge is internal so the cut is at most \(6-2=4\); otherwise degree sum is at most \(5\));
\item \(c_3\le 7\) (if \(c,d\) are both on the smaller side, degree sum is at most \(8\) minus at least \(2\) for the internal bridge; otherwise degree sum is at most \(3+2+2=7\));
\item \(c_4\le 7\), \(c_5\le 5\), \(c_6\le 3\) by complement symmetry.
\end{itemize}
Thus \(S(G_7,\sigma)\le 3+5+7+7+5+3=30\), and the result follows.
\end{proof}

\begin{figure}[htbp]
\centering
\begin{tikzpicture}[scale=1.0, every node/.style={circle,draw,inner sep=2pt}]
\node (c) at (0,0) {$c$};
\node (a) at (-1,1) {$a$};
\node (b) at (1,1) {$b$};
\node (d) at (0,-1) {$d$};
\node (e) at (1,-2) {$e$};
\node (f) at (2,-1) {$f$};
\node (g) at (1,0) {$g$};
\draw (a)--(b)--(c)--(a);
\draw (c)--(d);
\draw (d)--(e)--(f)--(g)--(d);
\end{tikzpicture}
\caption{\(G_7\): a triangle and a \(4\)-cycle connected by the bridge \(cd\).}
\label{fig:G7}
\end{figure}
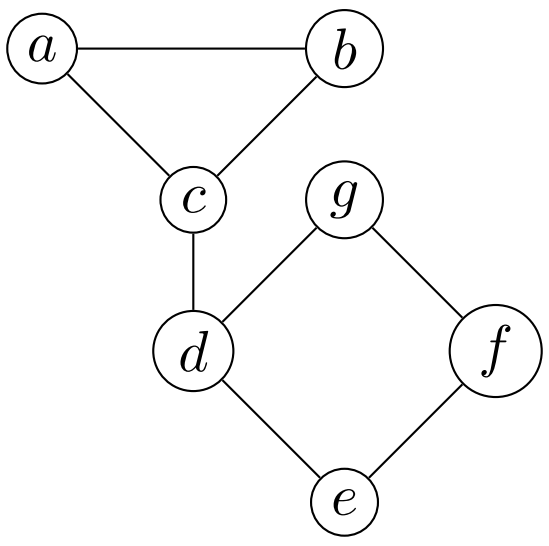

\begin{remark}
For \(G_7\), take the maximum-degree vertex \(u=c\) on the odd cycle \(C_3\) and delete \(ca\); the resulting bipartite graph \(H\) has bipartition sizes \(a=4,b=3\) and degrees \(d_G(u)=3\), \(d_G(v)=2\), \(d_G(w)=2\). Formula (7) gives the average
\[
\frac{7\cdot6}{2}+3+\frac{3\cdot1+3\cdot2}{2}
=21+3+4.5=28.5.
\]
So some permutation achieves at least \(29\); the explicit arrangement above reaches \(30\).
\end{remark}

\section{Corollaries and discussion}

\begin{corollary}[Single odd cycle]\label{cor:odd-cycle}
For \(G=C_n\) with \(n\) odd,
\[
S(C_n)\ge
\frac{(n-1)^2}{2}+n-1
=\frac{n^2-1}{2}
=\left\lfloor\frac{n^2}{2}\right\rfloor.
\]
This matches \(S(C_n)=\lfloor n^2/2\rfloor\), so the lower bound is tight in the degenerate unicyclic case.
\end{corollary}

\begin{corollary}[Bicyclic graphs with exactly one odd cycle]\label{cor:one-odd-bicyclic}
If \(G\) is a connected bicyclic graph with exactly one odd cycle, then \(m=n+1\) and
\[
\boxed{
S(G)\ge \frac{n(n+1)}2-1.
}
\]
\end{corollary}

\begin{corollary}[More even cycles]
If \(G\) has exactly one odd cycle and additional even cycles, then \(m>n+1\) and
\[
S(G)\ge
\left\lceil
\frac{(m-1)(n-1)}2+n-1
\right\rceil,
\]
which improves linearly in \(m\). Even cycles act as bipartite attachments contributing positively to the averaging count.
\end{corollary}

\subsection{Relation to the unicyclic and tree formulas}

Formula (7) reduces, in the single-odd-cycle case, to the unicyclic formula of \cite{Xu2026}. Indeed, for \(G=C_n\) with \(n\) odd, \(m=n\); after deleting the odd-cycle edge \(uv\), \(H=G-uv\) is a tree with \(|E(H)|=n-1\). Substituting into (7) gives
\[
\E S(G,\sigma)
=
\frac{(n-1)^2}{2}
+(a-1)
+\frac{(a-1)\bigl(d_G(u)-d_G(v)\bigr)+b\,d_G(w)}2.
\]
Using \(a+b=n\) and simplifying yields
\[
\E S(G,\sigma)
=
\frac{
n^2-1
+(a-1)\bigl(d_G(u)-d_G(v)\bigr)
+b\bigl(d_G(w)-2\bigr)
}{2},
\tag{10}
\]
which matches the structure of the unicyclic formula in \cite{Xu2026}. Thus (7) is a natural generalization in the setting ``delete an odd-cycle edge to obtain a general bipartite graph''.

The upper bound in Theorem \ref{thm:bicyclic-upper} relies on the Compression--Remounting Lemma \cite{XuTree2026} applied to the tree obtained by deleting two avoiding edges. This mirrors the tree case, where the lemma gives \(S(T)\le M_n\); the extra term \(2n-7\) comes from the two deleted edges, and the extremal graphs are classified in Corollary \ref{cor:extremal-bicyclic}.

We emphasize that Theorems \ref{thm:bipartite} and \ref{thm:one-odd} give lower bounds, not exact MaxLA for all graphs. Biregular bipartite graphs, complete multipartite graphs and single odd cycles provide equality families, but the full characterization of equality graphs still requires a case analysis by bipartite core, odd-cycle position and even-cycle attachment. Propositions \ref{prop:n6}, \ref{prop:n7}, \ref{prop:fig8} and \ref{prop:d331} show that the general lower bound for bicyclic graphs with exactly one odd cycle, and for figure-eight/dumbbell graphs, can be strictly exceeded.

\section{Open problems}

\begin{openproblem}[Equality structure for bipartite graphs]\label{op:bipartite-equality}
Characterize connected bipartite graphs \(G=(A\sqcup B,E)\) attaining
\[
S(G)=\left\lceil \frac{mn}{2}\right\rceil,
\]
where \(m=|E(G)|\). Known equality families include biregular bipartite graphs (Proposition \ref{prop:biregular}), such as complete bipartite graphs, stars, even cycles and regular bipartite graphs. Whether non-biregular bipartite graphs can attain \(\lceil mn/2\rceil\) via non-block arrangements remains open.
\end{openproblem}

\begin{openproblem}
Characterize the equality case
\[
S(G)=
\left\lceil
\frac{(m-1)(n-1)}2+n-1
\right\rceil
\]
for graphs with exactly one odd cycle. The single odd cycle \(C_n\) is a tight degenerate equality; the \(n=6,7\) bicyclic examples show that the general lower bound is not tight.
\end{openproblem}

\begin{openproblem}
Determine the exact MaxLA of the general dumbbell graph \(D(a,b,L)\). We have only \(D(3,3,1)=21\) and \(D(3,4,1)=30\); the general formula is still open.
\end{openproblem}

\section{Conclusion}

We established the tight upper bound for connected bicyclic graphs on \(n\ge9\) vertices:
\[
\boxed{
S(G)\le M_n+2n-7,
\qquad
M_n=\binom n2+\left\lfloor\frac{(n-2)^2}{4}\right\rfloor ,
}
\]
and characterized the extremal graphs within the range \(n\ge9\): for even \(n\) the extremal graph is unique up to isomorphism, while for odd \(n\) there are exactly two nonisomorphic extremal graphs, obtained by choosing whether the low-end block of the balanced bistar contains \(p\) or \(q\) leaves. The proof combines a two-avoiding-edge lemma with the Compression--Remounting Lemma for trees \cite{XuTree2026}. This improves the previous weak bound \(M_n+2n-4\) by \(3\).

We also proved two general lower bounds:
\[
\boxed{
\begin{aligned}
&\text{bipartite }G:\quad
S(G)\ge \left\lceil \frac{|E(G)|\,n}{2}\right\rceil ;\\[4pt]
&\text{exactly one odd cycle }G:\quad
S(G)\ge
\left\lceil
\frac{(|E(G)|-1)(n-1)}2+n-1
\right\rceil .
\end{aligned}}
\]
For bicyclic graphs these give \(S(G)\ge n(n+1)/2\) (bipartite) and \(S(G)\ge n(n+1)/2-1\) (exactly one odd cycle). We also gave exact formulas for complete bipartite and complete multipartite graphs, proved the biregular equality family, and computed exact values for figure-eight bicyclic graphs, \(D(3,3,1)\), \(G_7\), and \(H_n\). Full equality characterizations and exact formulas for general dumbbell graphs remain for future work.

\end{document}